\documentclass[11pt,a4paper]{article}
\usepackage[T1]{fontenc}
\usepackage[utf8]{inputenc}
\usepackage{lmodern}
\usepackage[margin=27mm]{geometry}
\usepackage{amsmath,amssymb,amsthm,mathtools,mathrsfs}
\usepackage{microtype,booktabs,enumitem}
\usepackage{xcolor}
\usepackage[colorlinks=true,linkcolor=blue!45!black,citecolor=blue!45!black,urlcolor=blue!45!black]{hyperref}
\hypersetup{
  pdftitle={Hamiltonian-Type Residue Functionals on Noncommutative Tori},
  pdfauthor={Jin Hong and Yong Wang},
  pdfsubject={Theoretical research in noncommutative geometry},
  pdfkeywords={Noncommutative torus, noncommutative residue, supertrace,
    torsion perturbation, Hodge-de Rham operator, spectral functional}
}
\allowdisplaybreaks[2]
\numberwithin{equation}{section}
\newtheorem{theorem}{Theorem}[section]
\newtheorem{proposition}[theorem]{Proposition}
\newtheorem{lemma}[theorem]{Lemma}
\newtheorem{corollary}[theorem]{Corollary}
\theoremstyle{definition}
\newtheorem{definition}[theorem]{Definition}

\theoremstyle{remark}
\newtheorem{remark}[theorem]{Remark}
\newcommand{\A}{\mathcal A_\Theta}
\newcommand{\E}{\mathcal E}
\newcommand{\HH}{\mathcal H}
\newcommand{\R}{\mathbb R}
\newcommand{\C}{\mathbb C}
\newcommand{\Z}{\mathbb Z}
\newcommand{\ii}{\mathrm i}
\newcommand{\dd}{\mathrm d}
\newcommand{\id}{\mathrm{id}}
\newcommand{\tr}{\operatorname{tr}}
\newcommand{\trL}{\operatorname{tr}_{\Lambda}}
\newcommand{\strL}{\operatorname{str}_{\Lambda}}

\newcommand{\Res}{\operatorname{Res}_\Theta}
\newcommand{\SRes}{\operatorname{SRes}_\Theta}
\newcommand{\LL}{\mathscr L}
\newcommand{\SL}{\mathscr L_\Gamma}
\newcommand{\End}{\operatorname{End}}
\newcommand{\vol}{\operatorname{vol}}
\newcommand{\Div}{\operatorname{div}_g}
\newcommand{\Tt}{\mathcal T}
\newcommand{\Cg}{\mathcal C_N}
\newcommand{\Eg}{\mathcal E_g}
\title{Hamiltonian-Type Residue Functionals on Noncommutative Tori}
\author{%
  Jin Hong$^{1,2}$\thanks{Email: \href{mailto:jhong@nenu.edu.cn}{jhong@nenu.edu.cn}.}
  \quad Yong Wang$^{2}$\thanks{Corresponding author.
    Email: \href{mailto:wangy581@nenu.edu.cn}{wangy581@nenu.edu.cn}.}\\[6pt]
  \small$^1$School of Mathematics and Statistics, Institute of Applied Mathematics,\\
  \small Yili Normal University, Yining, 835000, China\\[3pt]
  \small$^2$School of Mathematics and Statistics,\\
  \small Northeast Normal University, Changchun, 130024, China%
}
\date{}
\begin{document}
\maketitle
\begin{abstract}
We study an ordered Hamiltonian-type residue functional on even-dimensional
smooth noncommutative tori with a positive noncentral lapse. The metric is a
parameter-dependent positive real matrix, and the perturbed Hodge--de Rham
operator acts on a fixed exterior module. We derive the corresponding graded
residue formula and show that the exterior supertrace eliminates the velocity
term but retains a derivative contribution that disappears under the ordinary
trace. Perturbations contained in the left Clifford algebra give a vanishing
graded functional. By contrast, exterior-graded one-form perturbations yield
a lapse--divergence pairing, while the mixed perturbation
$c(S)+\ii c(T)\Gamma$ produces an explicit coupling between the lapse and the
contracted commutator of two algebra-valued three-forms. Positive lapses with
fixed trace separate this commutator density. A finite Fourier example gives
a nonzero value proportional to $\sin^2(\pi\Theta_{12})$. We also obtain
ordinary-trace formulas in terms of lapse and commutator energies, and explain
why exterior parity and Clifford chirality lead to different reductions.
\end{abstract}

\section{Introduction}
Noncommutative residues provide local expressions for geometric functionals
associated with Dirac-type operators. The spectral metric and Einstein
functionals of D\k{a}browski, Sitarz, and Zalecki \cite{DSZmetric}, their spectral
torsion functional \cite{DSZtorsion}, and the corresponding Hodge--Dirac
calculations \cite{DSZhodge} illustrate how the Clifford representation and the
choice of trace enter these expressions. Chiral spectral functionals for
odd perturbations, including chiral scalar-curvature residues, have been
studied by Bochniak, D\k{a}browski, Sitarz, and Zalecki
\cite[Section 4]{BDSZgeom}. In a noncommutative algebra, the order of
coefficients is an additional part of the construction.

Fixing a principal symbol leaves freedom in the lower-order coefficients.
Sitarz studied this freedom through residue minimality on the
noncommutative four-torus \cite{SitarzMinimal}. His calculation separates
the leading volume residue from a lower residue containing a weighted
commutator. Proposition~\ref{prop:volume} records the corresponding
leading-order distinction in our exterior-module setting.

Hamiltonian-type expressions involve a parameter derivative of the operator
and a lapse as well as inverse powers of its square. Hawkins related a
Hamiltonian gravitational action to time-dependent noncommutative geometry
\cite{Hawkins}. Wei and Wang evaluated a related scalar-weighted expression
for perturbed Hodge--de Rham operators on a fixed exterior bundle
\cite{WeiWang}. We consider an ordered noncentral-lapse expression on a
smooth noncommutative torus and take parameter derivatives in a fixed
exterior frame. We derive both the ordinary and graded residue formulas
by an ordered inverse-power recursion.

The issue addressed here is the effect of replacing the exterior trace by
the exterior supertrace in the presence of a noncentral lapse.
This replacement must be made before simplifying
the local matrix-valued potential. For an odd perturbation $\Psi$, the
ordinary trace annihilates
$[c^j,\partial_j\Psi]$, whereas its supertrace is twice the supertrace of
$c^j\partial_j\Psi$. Consequently, inserting a grading into a formula from
which this derivative term has already been removed gives an incorrect
graded functional.

We work on the full exterior module over a smooth noncommutative torus of
dimension $n=2m\ge4$. The spatial metric $g(t)$ is a positive real matrix,
and the lapse and perturbation coefficients may be noncentral.
Connes' pseudodifferential calculus in the form developed by Ha, Lee, and
Ponge \cite{HLP1,HLP2}, together with the residue trace of \cite{Ponge},
provides the analytic framework. Since the dimension is even, all inverse
powers used below are integer powers of $(D^2)^{-1}$. Thus the required
local formulas follow from a finite, ordered symbol recursion. Related ordered
Clifford and torsion residues on noncommutative tori are studied in
\cite{Wang2026}; broader perturbation constructions are discussed in
\cite{Zajac}.

Our main result is the graded local formula in Theorem~\ref{thm:general}
and its consequences in Section~\ref{sec:super}. Write
$\Gamma=(-1)^{\deg}$ for exterior parity,
$r=2^n$, $\rho=\sqrt{\det g}$, and
$\nu=\vol(S^{n-1})$. For self-adjoint algebra-valued three-forms
$S=\sum_I S_Ie^I$ and $T=\sum_I T_Ie^I$ in a numerical orthonormal
coframe, the perturbation
\[
 \Psi=c(S)+\ii c(T)\Gamma
\]
gives the unweighted formula
\begin{equation}\label{eq:intro-main}
 \mathscr L_{\Gamma;S,T}(1)
 =-3\ii r\nu\rho\,\tau\!\left(N\sum_I[S_I,T_I]\right).
\end{equation}
Here $I$ ranges over strictly increasing triples, $\tau$ is the canonical
trace, and the operator functional is defined in
Definition~\ref{def:hamilton}. Each of the two perturbations separately
has zero graded functional. Their joint contribution therefore comes
entirely from the cross term in the squared operator.
The algebraic pairing $\tau(N[S_I,T_I])$ is an ordinary trace-commutator
pairing; our result identifies its precise occurrence and coefficient in
this ordered graded residue.
Its relation to the weighted commutator in \cite{SitarzMinimal} is made
explicit in Remark~\ref{rem:sitarz-comparison}.

The formula has a useful separation property. If
$K=\ii\sum_I[S_I,T_I]$, then $K=K^*$ and $\tau(K)=0$.
Vanishing of \eqref{eq:intro-main} for every strictly positive smooth lapse
with $\tau(N)=1$ is equivalent to $K=0$
(Corollary~\ref{cor:detect}). This statement concerns the contracted
commutator, not the separate commutators. An explicit example on two
generators $U,V$ gives
\[
 \mathscr L_{\Gamma;S,T}(1)
 =-48\eta\,2^n\nu_{n-1}\sin^2(\pi\Theta_{12}),
\]
with a positive lapse $N=\kappa+\eta\ii[U+U^*,V+V^*]$.
Thus the graded residue can detect the deformation even though the spatial
metric is translation invariant.

The choice of grading is essential. Wang and Wang study Connes-type
perturbations involving spinor chirality, including $c(X)\gamma$ and
$\ii c(T)\gamma$ \cite{WWConnes}; related torsion constructions arise from
twisted spectral triples \cite{MNZ}. On the full exterior module, the
left Clifford realization of chirality
$\gamma_L=\ii^m c_1\cdots c_n$ differs from $\Gamma$.
Every left Clifford matrix has zero $\Gamma$-supertrace.
Accordingly, perturbations formed using $\gamma_L$ satisfy a vanishing
theorem for the exterior-supertrace functional, whereas the exterior-graded
analogues formed using $\Gamma$ need not vanish. We keep these constructions
separate throughout. These two exterior gradings also occur in
\cite[Section 4.2.1]{BDSZgeom}; the present comparison concerns their
different effects on the ordered noncentral-lapse functional.

The ordinary-trace results serve two purposes. They give explicit
specializations of the general noncentral-lapse formula to torsion and
exterior-graded perturbations, and they provide a comparison with the
graded calculation. Under a trace condition on the first-order
coefficients of $D^2$, the lapse correction is the negative of a sum of
Dirichlet and commutator energies.

The term \emph{torsion perturbation} refers here to an explicitly
prescribed Clifford three-form term. Identifying it with the torsion of a
specified noncommutative connection is a separate problem; comparisons
between algebraic and spectral torsion require additional structure
\cite{DLM}. Likewise, obstructions to a tensorial spectral Einstein
functional in the presence of torsion \cite{BDSZ} concern a different
construction. We make no tensorial Einstein claim and no identification
of our ordered residue with a Hamiltonian obtained by a Legendre transform.

Section~\ref{sec:background} fixes the analytic and grading conventions.
Section~\ref{sec:general} proves the ordinary and graded local formulas.
Sections~\ref{sec:torsion} and \ref{sec:connes} treat ordinary-trace
specializations. Section~\ref{sec:super} establishes the vanishing and
coupling results, and Section~\ref{sec:examples} gives exact Fourier
evaluations.

\section{The exterior module and residue conventions}\label{sec:background}
\subsection{The smooth noncommutative torus}
Let $\Theta$ be a real skew-symmetric $n\times n$ matrix, with $n=2m\ge4$.
The smooth noncommutative torus $\A$ consists of rapidly decreasing Fourier
series in unitary generators satisfying
\[
 U_jU_k=e^{2\pi\ii\Theta_{jk}}U_kU_j.
\]
We use the ordered monomials $U^\ell=U_1^{\ell_1}\cdots U_n^{\ell_n}$,
$\ell\in\Z^n$. The canonical faithful trace and the commuting real
derivations are
\begin{equation}\label{eq:deriv}
 \tau\left(\sum_\ell a_\ell U^\ell\right)=a_0,\qquad
 \partial_j(U^\ell)=\ii\ell_jU^\ell.
\end{equation}
They satisfy
\begin{equation}\label{eq:ibp}
 \partial_j(a^*)=(\partial_ja)^*,\qquad
 \tau(\partial_ja)=0,\qquad
 \tau(a\partial_jb)=-\tau((\partial_ja)b).
\end{equation}
We reserve $\mathfrak D_j=\ii^{-1}\partial_j$ for the derivation in the
symbol composition formula. Thus $\mathfrak D_j(U^\ell)=\ell_jU^\ell$
and $\mathfrak D_j(a^*)=-(\mathfrak D_ja)^*$.

\subsection{Metrics, operators, and temporal identification}
Set $\E=\A\otimes\Lambda^\bullet\C^n$, a free right $\A$-module of rank
$r=2^n$, with all coefficient matrices acting on the left.
Fix the coordinate exterior basis. Exterior multiplication $\varepsilon_j$
and contraction $\iota_j$ satisfy
\begin{equation}\label{eq:car}
 \{\varepsilon_i,\varepsilon_j\}=\{\iota_i,\iota_j\}=0,\qquad
 \{\varepsilon_i,\iota_j\}=\delta_{ij}\id.
\end{equation}
Let $g:I\to\operatorname{Sym}_n^+(\R)$ be smooth on an interval $I$.
The metric on covectors is $g^{-1}=(g^{ij})$.
Its induced exterior inner product, the trace $\tau$, and
$\rho=\sqrt{\det g}$ define a Hilbert completion $\HH_t$.
If $G_t$ is the numerical exterior Gram matrix, this inner product is
$\rho\sum_{J,K}(G_t)_{JK}\tau(a_J^*b_K)$.

We consider
\begin{equation}\label{eq:operator}
 c_t^j=\varepsilon_j-g^{ij}\iota_i,\qquad
 D_t^0=c_t^j\partial_j=d+d_t^*,\qquad D_t=D_t^0+\Psi_t,
\end{equation}
where $\Psi_t\in\A\otimes\End(\Lambda^\bullet\C^n)$ is smooth and
self-adjoint for the exterior metric.
Then $(c_t^j)^*=-c_t^j$ and
\begin{equation}\label{eq:clifford}
 \{c_t^i,c_t^j\}=-2g^{ij}\id,\qquad
 \sigma_1(D_t)=\ii c_t^j\xi_j,\qquad
 q_t(\xi)=g^{ij}\xi_i\xi_j.
\end{equation}
Exterior parity is the time-independent operator
\begin{equation}\label{eq:Gamma}
 \Gamma|_{\Lambda^p\C^n}=(-1)^p\id.
\end{equation}
The perturbation is called odd when $\Gamma\Psi_t=-\Psi_t\Gamma$.

\begin{proposition}\label{prop:analytic}
At each $t$, $D_t$ is essentially self-adjoint on the smooth module,
its closure has first Sobolev domain, and its resolvent is compact.
For $a\in\A$, the commutator $[D_t,a]$ is bounded.
The resulting spectral triple is $p$-summable for every $p>n$.
For odd $\Psi_t$, it is even with grading $\Gamma$.
\end{proposition}
\begin{proof}
On the Fourier subspace indexed by $\ell$, $D_t^0$ is the Hermitian
matrix $\ii c_t^j\ell_j$ and its square is
$g^{ij}\ell_i\ell_j\id$. Positive definiteness gives the Sobolev graph
norm, compact resolvent, and $p$-summability for $p>n$.
Fourier polynomials are dense in the graph norm.
The bounded self-adjoint perturbation $\Psi_t$ preserves the domain and
these conclusions. Finally,
$[D_t,a]=c_t^j\partial_ja+[\Psi_t,a]$ is a bounded smooth multiplier.
\end{proof}
No real structure or first-order condition is imposed, and no abstract
regularity assumption is needed for the symbol calculations below.

All parameter derivatives are taken in the fixed coordinate exterior basis:
\begin{equation}\label{eq:time}
 \dot D_t=-\dot g^{ij}\iota_i\partial_j+\dot\Psi_t,\qquad
 H=g^{-1}\dot g,\qquad
 K_g=\frac{(\tr H)^2+2\tr(H^2)}{16}.
\end{equation}
The matrix $H$ is similar to a real symmetric matrix, so $K_g\ge0$.
The derivative $\dot D_t$ need not be self-adjoint on $\HH_t$.
A numerical orthonormal change at a fixed time will be used for Clifford
contractions and angular integrals. It is only a change of basis in the
real span of the derivations and exterior generators; it does not assert
an automorphism of the Fourier lattice. This temporary basis is not
differentiated in time.

\subsection{Ordinary and graded residues}
Write
\[
 \trL(\id)=r,\qquad \Tt=\tau\circ\trL,\qquad
 \strL B=\trL(\Gamma B),\qquad \Tt_\Gamma=\tau\circ\strL.
\]
The total trace $\Tt$ is cyclic. The partial matrix trace $\trL$ is not
cyclic for arbitrary algebra-valued matrices, although numerical matrices
may be moved cyclically through it. The corresponding signed rule holds
for the partial supertrace when one factor is a numerical homogeneous
matrix.

Our left-symbol convention is
\begin{equation}\label{eq:composition}
 \sigma(PQ)\sim\sum_\alpha\frac1{\alpha!}
 (\partial_\xi^\alpha\sigma(P))(\mathfrak D^\alpha\sigma(Q)).
\end{equation}
The coefficient order is retained. For a classical integer-order operator
we define
\begin{align}
 \Res(P)&=\int_{|\xi|=1}\tau\bigl(\trL\sigma_{-n}(P)(\xi)\bigr)\dd S(\xi),
 \label{eq:residue}\\
 \SRes(P)&=\Res(\Gamma P)
 =\int_{|\xi|=1}\tau\bigl(\strL\sigma_{-n}(P)(\xi)\bigr)\dd S(\xi).
 \label{eq:superresidue}
\end{align}
The ordinary residue is a trace and vanishes on smoothing operators
\cite{Ponge}. For homogeneous $P,Q$,
\begin{equation}\label{eq:gradedcyclic}
 \SRes(PQ)=(-1)^{|P||Q|}\SRes(QP).
\end{equation}
When the parities differ, both sides vanish; when they agree, the identity
follows from ordinary residue cyclicity and the commutation rule with
$\Gamma$.

The normalization in \eqref{eq:residue} is the toroidal one. In the
commutative limit the torus has period $2\pi$ and $\tau$ is spatial
averaging. Thus it corresponds to the classical residue with
$(2\pi)^{-n}$ preceding the coordinate integral; no further such factor
is inserted. We use $\nu=\nu_{n-1}=\vol(S^{n-1})$ throughout.

\begin{proposition}[Volume residues and zero-order perturbations]
\label{prop:volume}
Fix $t$ and write $D=D_t^0+\Psi_t$, with $\Psi_t$ any smooth self-adjoint
zero-order perturbation. For every $f\in\A$, acting by left multiplication
and as the identity on the exterior factor,
\begin{equation}\label{eq:volume-residues}
 \Res(f|D|^{-n})=r\nu\rho\,\tau(f),
 \qquad
 \SRes(f|D|^{-n})=0.
\end{equation}
Here the negative power is defined to vanish on $\ker D$.
Both identities are independent of $\Psi_t$; no oddness assumption on
$\Psi_t$ is required.
\end{proposition}
\begin{proof}
The principal symbol of $D^2$ is $q(\xi)\id$, where
$q(\xi)=g^{ij}\xi_i\xi_j$. Since $n=2m$, the operator
$|D|^{-n}=(D^2)^{-m}$ has leading symbol $q^{-m}\id$.
The kernel projection is smoothing and does not affect either residue.
Left multiplication by $f$ has symbol independent of $\xi$, so
\[
 \sigma_{-n}(f|D|^{-n})=f q^{-n/2}\id.
\]
To evaluate the angular integral, polar coordinates give
\[
 \pi^{n/2}\rho
 =\int_{\R^n}e^{-q(\xi)}\dd\xi
 =\frac{\Gamma(n/2)}2
   \int_{|\xi|=1}q(\xi)^{-n/2}\dd S(\xi).
\]
Thus the last integral is $\rho\nu$. Applying
$\trL(\id)=r$ and $\strL(\id)=0$ proves
\eqref{eq:volume-residues}.
\end{proof}
The graded identity here uses the fixed insertion $\Gamma$ in
\eqref{eq:superresidue}; it does not assert that a non-odd perturbation
defines an even spectral triple. These leading residues contain no
zero-order perturbation data. The lower-order symbols considered next
are therefore essential for the couplings studied in this paper.

\section{The ordered functional and its local formulas}\label{sec:general}
Fix $t$ and suppress it from the notation. Let $N=N^*\in\A$ be strictly
positive in the $C^*$-completion, put $M=N^{-1}\in\A$, and let $f\in\A$.
Set $A=D^2$. Negative powers vanish on $\ker A$. Elliptic regularity
makes the kernel projection smoothing, so parametrices give the same
residues. No negative power is differentiated in time.

\begin{definition}\label{def:hamilton}
The ordered Hamiltonian-type functional is
\begin{align}
 \LL(f)={}&\Res\!\left[fM|D|^{-n-4}
 \left(\frac{n(n+2)}8(D\dot D)^2+
       \frac{n(n-4)}8D^2\dot D^2\right)\right]\notag\\
 &+\left(\frac6{n-2}+\beta\right)\Res(fN|D|^{2-n})
 -\beta\Res(fNAMA N|D|^{-n-2}),
 \quad\beta=\frac{n(n-2)}{16}.
 \label{eq:hamilton}
\end{align}
For an odd perturbation $\Psi$, its exterior-graded version $\SL(f)$ is
defined by replacing each occurrence of $\Res$ in \eqref{eq:hamilton}
by $\SRes$, with the factor order unchanged.
\end{definition}
The factor order in \eqref{eq:hamilton} is part of the definition.
Different orderings of a noncentral lapse define different functionals.

The squared operator and its matrix-valued potential are
\begin{align}
 A&=-g^{ij}\partial_i\partial_j+b^j\partial_j+V_0,\qquad
 b^j=\{c^j,\Psi\},\quad V_0=c^j\partial_j\Psi+\Psi^2,
 \label{eq:square}\\
 E_\Psi&=V_0-\frac12\partial_jb^j+\frac14g_{ij}b^ib^j
 =\Psi^2+\frac12[c^j,\partial_j\Psi]+\frac14g_{ij}b^ib^j.
 \label{eq:E}
\end{align}
The sign of $E_\Psi$ in this definition is fixed by \eqref{eq:E}; it is
not a separate convention for the potential of a generalized Laplacian.
Introduce
\begin{align}
 u^j&=2Mg^{ij}\partial_iN-M[b^j,N],\label{eq:u}\\
 w&=Mg^{ij}\partial_i\partial_jN-Mb^j\partial_jN-M[V_0,N],\label{eq:w}\\
 Q&=N\left(w+\frac2n\partial_ju^j-\frac1n g_{ij}b^iu^j
             +\frac{n+2}{2n}g_{ij}u^ib^j\right).
 \label{eq:Q}
\end{align}
All these expressions are algebra-valued matrices, with no commutativity
assumption on their coefficients.

\subsection{The inverse-power recursion}
\begin{lemma}\label{lem:recursion}
Let $q=g^{ij}\xi_i\xi_j$ and $b\xi=b^j\xi_j$. For every integer $k\ge1$,
\begin{align}
 \sigma_{-2k}(A^{-k})&=q^{-k}\id,\label{eq:power0}\\
 \sigma_{-2k-1}(A^{-k})&=-k\ii(b\xi)q^{-k-1},\label{eq:power1}\\
 \sigma_{-2k-2}(A^{-k})&=-kV_0q^{-k-1}
 -\frac{k(k+1)}2(b\xi)^2q^{-k-2}\notag\\
 &\quad+k(k+1)g^{i\ell}(\partial_ib^j)\xi_\ell\xi_jq^{-k-2}.
 \label{eq:power}
\end{align}
\end{lemma}
\begin{proof}
Solving $\sigma(A)\#\sigma(A^{-1})=\id$ first gives
\[
 r_{-2}=q^{-1},\qquad r_{-3}=-\ii(b\xi)q^{-2},
\]
and
\[
 r_{-4}=-V_0q^{-2}-(b\xi)^2q^{-3}
       +2g^{i\ell}(\partial_ib^j)\xi_\ell\xi_jq^{-3}.
\]
All spatial derivatives of $q$ vanish. Multiplying $A^{-k}$ by $A^{-1}$,
the second subleading order consists of the three products of relative
orders $(0,2)$, $(1,1)$, $(2,0)$ and the term
$\partial_{\xi_i}(q^{-k})\mathfrak D_i r_{-3}$.
The resulting coefficients of $V_0$, $(b\xi)^2$, and
$g^{i\ell}(\partial_ib^j)\xi_\ell\xi_j$ are
$-(k+1)$, $-(k+1)(k+2)/2$, and $(k+1)(k+2)$.
No algebra coefficients have been interchanged, proving the induction.
\end{proof}
For related parametrix recursions with a noncentral principal coefficient,
see \cite[Section 2.1 and proof of Proposition 4.1]{SitarzMinimal}.
Here the numerical, spatially constant $q$ makes all its spatial
derivatives vanish and allows the closed formulas above.
Gaussian integration gives
\begin{align}
 \int_{|\xi|=1}q^{-n/2}\dd S&=\rho\nu,\notag\\
 \int_{|\xi|=1}\xi_i\xi_jq^{-n/2-1}\dd S&=\frac{\rho\nu}{n}g_{ij},
 \label{eq:moments}\\
 \int_{|\xi|=1}\xi_i\xi_j\xi_k\xi_\ell q^{-n/2-2}\dd S
 &=\frac{\rho\nu}{n(n+2)}
 (g_{ij}g_{k\ell}+g_{ik}g_{j\ell}+g_{i\ell}g_{jk}).\notag
\end{align}
Taking $k=(n-2)/2$ in Lemma~\ref{lem:recursion} yields the untraced identity
\begin{equation}\label{eq:untraced}
 \int_{|\xi|=1}\sigma_{-n}(A^{-(n-2)/2})\dd S
 =-\frac{n-2}{2}\nu\rho E_\Psi.
\end{equation}

\subsection{The graded local formula}
\begin{theorem}\label{thm:general}
Define
\begin{equation}\label{eq:v}
 v_\Psi=\frac1r\trL\left(\Psi^2+\frac14g_{ij}b^ib^j\right).
\end{equation}
For the ordinary functional,
\begin{equation}\label{eq:ordinary}
 \LL(f)=r\nu\rho\left[K_g\tau(fM)-3\tau(fNv_\Psi)\right]
       +\beta\nu\rho\,\Tt(fQ).
\end{equation}
If $\Psi$ is odd, the exterior-graded functional satisfies
\begin{equation}\label{eq:super-general}
 \SL(f)=\nu\rho\left[
 -3\tau(fN\strL E_\Psi)+\beta\tau(f\strL Q)\right].
\end{equation}
In particular, its velocity contribution vanishes.
\end{theorem}
\begin{proof}
We derive the ordinary and graded formulas together, retaining the
matrix-valued expressions until the trace is taken.
Since $c^j$ is numerical,
$\trL[c^j,\partial_j\Psi]=0$, so \eqref{eq:untraced} gives
\[
 \Res(F|D|^{2-n})=-\frac{n-2}{2}r\nu\rho\,\tau(Fv_\Psi).
\]
Under the supertrace, both $c^j$ and $\partial_j\Psi$ are odd and instead
\begin{equation}\label{eq:derivative-survives}
 \strL[c^j,\partial_j\Psi]
 =2\strL(c^j\partial_j\Psi).
\end{equation}
Thus the full potential \eqref{eq:E} must be retained.

Next, $[A,M]N=-M[A,N]=u^j\partial_j+w$. For $P=NA[A,M]N$,
the order-three and order-two symbols are
\[
 p_3=\ii Nq\,u^j\xi_j,\qquad
 p_2=N\left(2g^{ij}(\partial_iu^k)\xi_j\xi_k+qw-b^iu^j\xi_i\xi_j\right).
\]
Only $p_2q^{-(n+2)/2}$ and
$p_3\sigma_{-n-3}(A^{-(n+2)/2})$ contribute to the required order.
The only additional derivative term vanishes because the right principal
symbol is spatially constant.
Equations \eqref{eq:power1} and \eqref{eq:moments} therefore give
\[
 \int_{|\xi|=1}\sigma_{-n}(PA^{-(n+2)/2})\dd S=\nu\rho Q
\]
before taking either trace. The exact rearrangement
\[
 NAMA N|D|^{-n-2}
 =N|D|^{2-n}-P|D|^{-n-2}\quad\bmod\Psi^{-\infty}
\]
then reduces the two static terms to $6/(n-2)$ times the static residue
and $\beta$ times the correction residue.

For the velocity term, make a numerical orthonormal change at the fixed
time and let $h$ represent $\dot g$ in that frame.
The leading symbols of $D$ and $\dot D$ are
$\ii c(\xi)$ and $\ii\iota(h\xi)$.
Since $\iota(h\xi)^2=0$, the term containing $D^2\dot D^2$
has order at most $-n-1$. Put $s=\langle\xi,h\xi\rangle$.
The CAR relations yield
\[
 (c(\xi)\iota(h\xi))^2=s\,c(\xi)\iota(h\xi),\qquad
 \trL(c(\xi)\iota(h\xi))=\frac r2s.
\]
The fourth angular moment gives the ordinary contribution
$r\nu\rho K_g\tau(fM)$. For the supertrace,
$\strL(c(\xi)\iota(\eta))=0$ when $n\ge2$.
Indeed, each possible diagonal term has at most one creation--annihilation
pair, and summing parity over an unused exterior index cancels it.
Hence the velocity super-residue vanishes. The preceding identities
prove both formulas.
\end{proof}

\begin{remark}
Replacing $\trL$ by $\strL$ in \eqref{eq:v} alone does not yield
\eqref{eq:super-general}. The derivative term in
\eqref{eq:derivative-survives} is essential for the one-form coupling
in Theorem~\ref{thm:divergence}.
Derivative contributions to chiral scalar-curvature residues are already
present in \cite[Proposition 4.4]{BDSZgeom}. Formula
\eqref{eq:super-general} keeps the matrix-valued potential before applying
the algebra trace and adds the correction $Q$ determined by the specified
noncentral ordering. Coefficient commutators therefore cannot be
discarded before multiplication by $fN$.
\end{remark}

\begin{proposition}\label{prop:real}
The unweighted value $\LL(1)$ is real. For odd $\Psi$, $\SL(1)$ is real
as well. No reality assertion is made for arbitrary ordered weighted
values with self-adjoint $f$.
\end{proposition}
\begin{proof}
The ordinary velocity expression is real and its graded version vanishes.
The product $NAMA N$ is formally self-adjoint, as are the inverse powers.
Taking adjoints and using residue cyclicity proves reality of the ordinary
static residues. For odd $\Psi$, all these even products commute with
$\Gamma$, so the same argument applies to the graded residues.
\end{proof}
On a compact parameter interval, a real action for a self-adjoint weight
may be defined by integrating $\operatorname{Re}\LL_t(f_t)$ or
$\operatorname{Re}\mathscr L_{\Gamma,t}(f_t)$.
The local formulas give smooth dependence on the smooth coefficient
families even when the kernel dimension changes.

\section{Three-form perturbations and commutator energies}\label{sec:torsion}
\subsection{A reduction for trace-free first-order coefficients}
For a positive invertible lapse $N$ and a self-adjoint element $a\in\A$, set
\begin{equation}\label{eq:energies}
 \Eg(N)=g^{ij}\tau\bigl((\partial_iN)N^{-1}(\partial_jN)\bigr),
 \qquad
 \Cg(a)=\tau\bigl([a,N]^*N^{-1}[a,N]\bigr).
\end{equation}
Both quantities are nonnegative. Indeed, after a real linear change of frame, the first is a sum of terms of the form $\tau(x^*N^{-1}x)$; the second already has this form. Since $\tau$ is faithful and $N$ is invertible,
\begin{equation}\label{eq:commutator-zero}
 \Cg(a)=0\quad\Longleftrightarrow\quad[a,N]=0.
\end{equation}
These are quadratic forms in the indicated derivatives or commutators, with the order of the factors fixed as displayed.

\begin{lemma}\label{lem:energy}
Suppose that the first-order coefficients $b^j=\{c^j,\Psi\}$ satisfy
$\trL b^j=0$ as identities in $\A$. Then
\begin{equation}\label{eq:Qenergy}
 \Tt(Q)=-\frac{4r}{n}\Eg(N)
 -\frac1n g_{ij}\Tt\bigl([b^i,N]^*N^{-1}[b^j,N]\bigr).
\end{equation}
Consequently,
\begin{align}
 \frac{\LL(1)}{r\nu\rho}
 ={}&K_g\tau(N^{-1})-3\tau(Nv_\Psi)-\frac{n-2}{4}\Eg(N)\notag\\
 &-\frac{n-2}{16r}g_{ij}
 \Tt\bigl([b^i,N]^*N^{-1}[b^j,N]\bigr).
 \label{eq:energygeneral}
\end{align}
\end{lemma}
\begin{proof}
Work in a numerical orthonormal frame at the fixed parameter value and write
$M=N^{-1}$ and $K^a=[b^a,N]$. Since $\Psi$ is self-adjoint and $c_a^*=-c_a$,
we have $(b^a)^*=-b^a$ and hence $(K^a)^*=K^a$.

Equation~\eqref{eq:w} gives $\Tt(Nw)=0$: the Laplacian term has zero canonical trace, the total commutator has zero total trace, and the remaining term vanishes because $\trL b^a=0$. Integration by parts in the term containing $\partial_a u^a$ gives
\[
 \frac2n\Tt(N\partial_a u^a)
 =-\frac2n\Tt((\partial_aN)u^a)
 =-\frac{4r}{n}\Eg(N).
\]
The contribution involving $K^a$ vanishes here because
$\trL K^a=[\trL b^a,N]=0$. The parts of the final two products in
\eqref{eq:Q} containing derivatives of $N$ vanish for the same reason.
The remaining expression is
\[
 \frac1n\Tt(Nb^aMK^a)
 -\frac{n+2}{2n}\Tt(K^ab^a).
\]
The last term is zero by cyclicity of the total trace. Expanding the first term without changing the order of its algebra coefficients, we obtain
\[
 \Tt(K^aMK^a)
 =\Tt(N(b^a)^2)-\Tt(Nb^aMb^aN)
 =-\Tt(Nb^aMK^a).
\]
This proves~\eqref{eq:Qenergy} in the orthonormal frame. Restoring the numerical metric contractions gives the asserted coordinate formula. Equation~\eqref{eq:energygeneral} now follows from~\eqref{eq:ordinary}. Only cyclicity of $\Tt=\tau\circ\trL$, rather than cyclicity of the partial matrix trace on arbitrary algebra-valued matrices, has been used.
\end{proof}

\subsection{The three-form model}
At a fixed parameter value, choose a positively oriented numerical orthonormal coframe $\{e^a\}_{a=1}^n$. Let
\begin{equation}\label{eq:Tdef}
 T=\sum_{a<b<c}T_{abc}\,e^a\wedge e^b\wedge e^c,
 \qquad T_{abc}=T_{abc}^*\in\A,
 \qquad
 c(T)=\sum_{a<b<c}T_{abc}c_ac_bc_c,
\end{equation}
where $c_a=c(e^a)$. Equivalently, after extending the coefficients by total antisymmetry,
$c(T)=\frac16T_{abc}c_ac_bc_c$. We consider
\begin{equation}
 D_T=D^0+\lambda c(T),\qquad\lambda\in\R.
\end{equation}
The coefficients and $\lambda$ may depend smoothly on the parameter. The perturbation is self-adjoint and odd, since $(c_ac_bc_c)^*=c_ac_bc_c$ for distinct indices. No commutation condition is imposed on the coefficients of $T$ or on their commutators with $N$.

\begin{theorem}[Three-form Hamiltonian residue]\label{thm:torsion}
For the perturbation $\lambda c(T)$,
\begin{equation}\label{eq:torsion-main}
 \begin{aligned}
 \frac{\LL_T(1)}{r\nu\rho}
 ={}&K_g\tau(N^{-1})
 +6\lambda^2\sum_{a<b<c}\tau(NT_{abc}^2)\\
 &-\frac{n-2}{4}\Eg(N)
 -\frac{3(n-2)\lambda^2}{4}
   \sum_{a<b<c}\Cg(T_{abc}).
 \end{aligned}
\end{equation}
If $\lambda\ne0$, the final term vanishes precisely when every coefficient $T_{abc}$ commutes with the lapse.
\end{theorem}
\begin{proof}
For a strictly increasing triple $I$, write $C_I=c_I$ and
$B_{aI}=\{c_a,C_I\}$. If $a\notin I$, then $B_{aI}=0$. If $a\in I$, it is $\pm2$ times the quadratic Clifford monomial obtained by deleting $a$ from $I$. Orthogonality of the Clifford monomials under the exterior trace gives
\begin{equation}\label{eq:clifftraces}
 \frac1r\trL(C_IC_J)=\delta_{IJ},
 \qquad \trL B_{aI}=0,
 \qquad
 \frac1r\sum_a\trL(B_{aI}B_{aJ})=-12\delta_{IJ}.
\end{equation}
For completeness, every nonempty reduced Clifford monomial has zero diagonal in the exterior basis associated with the orthonormal coframe. The first identity follows because $C_I^2=\id$; the last follows because a fixed triple has three possible deleted indices and each resulting quadratic monomial has square $-\id$.

Evaluating these numerical traces before multiplying the algebra coefficients yields the identities
\[
 v_{\lambda c(T)}=-2\lambda^2\sum_I T_I^2,
 \qquad
 \frac1r\sum_a\Tt\bigl([b^a,N]^*M[b^a,N]\bigr)
 =12\lambda^2\sum_I\Cg(T_I).
\]
The order of the coefficients is unchanged in both calculations. Substitution into Lemma~\ref{lem:energy} proves~\eqref{eq:torsion-main}. The final assertion follows from~\eqref{eq:commutator-zero}.
\end{proof}

\begin{remark}[Torsion normalization]
The coupling $\lambda$ refers to the explicitly specified zero-order term. In the classical spin setting, the connection convention
$\nabla^T=\nabla^L+\frac12T$ leads to the spin Dirac perturbation
$\frac34c(T)$; a rescaling of the torsion tensor changes this coefficient. Here $D^0+\lambda c(T)$ is a Clifford three-form perturbation of the Hodge--Dirac operator. An identification with an operator induced by a particular connection on the exterior module would require additional geometric data.
\end{remark}

\begin{corollary}
If the lapse is spatially constant, $N=N(t)1$, then
\begin{equation}
 \frac{\LL_T(1)}{r\nu\rho}
 =\frac{K_g}{N}
 +6\lambda^2N\sum_I\tau(T_I^2).
\end{equation}
For an arbitrary lapse, neither spatial nor parameter derivatives of $T$ occur in~\eqref{eq:torsion-main}.
\end{corollary}
The last statement concerns this particular residue order and does not assert independence of the full spectrum from derivatives of the perturbation.

\section{Connes-type perturbations and the choice of grading}\label{sec:connes}
\subsection{Left chirality and exterior parity}
The left Clifford chirality operator in an oriented numerical orthonormal frame is
\begin{equation}\label{eq:chirality}
 \gamma_L=\ii^m c_1\cdots c_n.
\end{equation}
It is a self-adjoint involution and anticommutes with every $c_a$. On the full exterior module, it differs from the degree grading $\Gamma$ in~\eqref{eq:Gamma}. For example, $\Gamma$ fixes scalar forms, whereas $\gamma_L$ maps a scalar form to a nonzero multiple of the volume form.

The spinorial Connes-type models in~\cite{WWConnes} use spinor chirality. Their left Clifford realization on the exterior module uses $\gamma_L$. Replacing this operator by exterior parity $\Gamma$ defines a different graded model. The ordinary-residue calculations below concern the exterior-parity models. The basic models below correspond to taking the auxiliary bundle to be a trivial line and its endomorphism to be the identity; the algebra-valued coefficients are specified directly.

\subsection{Perturbations defined by exterior parity}
For self-adjoint coefficients of a one-form $X=\sum_aX_ae^a$ and a three-form $T=\sum_IT_Ie^I$, set
\begin{equation}\label{eq:connes-models}
 \Psi_X=c(X)\Gamma,\qquad
 \Psi_{T,\Gamma}=\ii c(T)\Gamma.
\end{equation}
Both perturbations are self-adjoint and odd. In fact,
\[
 (c(X)\Gamma)^*=c(X)\Gamma,
 \qquad
 (c(T)\Gamma)^*=-c(T)\Gamma.
\]
Thus the factor $\ii$ belongs to the three-form model and not to the one-form model under the present Clifford convention.

\begin{theorem}\label{thm:connes-ordinary}
The ordinary Hamiltonian residues of the two models in~\eqref{eq:connes-models} are
\begin{align}
 \frac{\LL_X(1)}{r\nu\rho}
 ={}&K_g\tau(M)+3(n-2)\sum_a\tau(NX_a^2)
 -\frac{n-2}{4}\Eg(N)\notag\\
 &-\frac{(n-1)(n-2)}4\sum_a\Cg(X_a),
 \label{eq:axial1}\\
 \frac{\LL_{T,\Gamma}(1)}{r\nu\rho}
 ={}&K_g\tau(M)+3(n-4)\sum_I\tau(NT_I^2)
 -\frac{n-2}{4}\Eg(N)\notag\\
 &-\frac{(n-3)(n-2)}4\sum_I\Cg(T_I).
 \label{eq:axial3}
\end{align}
\end{theorem}
\begin{proof}
For the first model, use the numerical matrices $F_a=c_a\Gamma$.
They satisfy $\trL(F_aF_b)=r\delta_{ab}$ and
\[
 \{c_j,F_a\}=[c_j,c_a]\Gamma.
\]
The latter vanishes when $j=a$ and equals $2c_jc_a\Gamma$ otherwise.
Its trace is zero, and contraction of the product of two such anticommutators gives
$-4(n-1)r\delta_{ab}$. Hence
\[
 v_{\Psi_X}=-(n-2)\sum_aX_a^2,\qquad
 \frac1r\sum_j\Tt\bigl([b^j,N]^*M[b^j,N]\bigr)
 =4(n-1)\sum_a\Cg(X_a).
\]
Lemma~\ref{lem:energy} proves~\eqref{eq:axial1}.

For the second model, take $F_I=\ii c_I\Gamma$. Then
$\trL(F_IF_J)=r\delta_{IJ}$ and
$\{c_j,F_I\}=\ii[c_j,c_I]\Gamma$. This anticommutator is nonzero only when $j\notin I$, so each triple contributes for exactly $n-3$ indices. The contracted product trace is therefore $-4(n-3)r\delta_{IJ}$. These trace identities give
\[
 v_{\Psi_{T,\Gamma}}=-(n-4)\sum_I T_I^2,\qquad
 \frac1r\sum_j\Tt\bigl([b^j,N]^*M[b^j,N]\bigr)
 =4(n-3)\sum_I\Cg(T_I).
\]
Applying Lemma~\ref{lem:energy} again proves~\eqref{eq:axial3}.
\end{proof}

\begin{corollary}\label{cor:combined}
For $\Psi=c(T)+c(X)\Gamma$, the ordinary residue is
\begin{align}
 \frac{\LL_{T,X}(1)}{r\nu\rho}
 ={}&K_g\tau(M)+6\sum_I\tau(NT_I^2)
 +3(n-2)\sum_a\tau(NX_a^2)\notag\\
 &-\frac{n-2}{4}\Eg(N)\notag\\
 &-\frac{n-2}{4}
 \left(3\sum_I\Cg(T_I)+(n-1)\sum_a\Cg(X_a)\right).
\end{align}
\end{corollary}
\begin{proof}
Every mixed numerical trace contains $\trL(\Gamma c_J)$ for a left Clifford monomial $c_J$. This vanishes by Lemma~\ref{lem:vanish} below. The two potentials and the two commutator energies therefore add, while the lapse energy occurs only once.
\end{proof}

\section{Vanishing and nonzero graded couplings}\label{sec:super}
\subsection{The pure left Clifford obstruction}
\begin{lemma}\label{lem:vanish}
Every numerical matrix $C$ in the left Clifford algebra satisfies
$\strL C=0$. The assertion extends coefficientwise to left Clifford matrices with coefficients in $\A$.
\end{lemma}
\begin{proof}
In the exterior basis associated with a numerical orthonormal coframe, a nonempty reduced Clifford monomial $c_{i_1}\cdots c_{i_p}$ changes the occupancy of each index in its support. It therefore has zero diagonal, as does its product with the diagonal matrix $\Gamma$. For the empty monomial,
\[
 \strL\id=\sum_{p=0}^n(-1)^p\binom np=(1-1)^n=0.
\]
The result follows by linearity.
\end{proof}

\begin{theorem}\label{thm:purezero}
Suppose that $\Psi$ is an odd perturbation whose numerical matrix factors lie in the left Clifford algebra. Then, for every weight $f$ and every positive invertible lapse $N$,
\begin{equation}\label{eq:purezero}
 \SL(f)=0.
\end{equation}
In particular, this holds for $\lambda c(T)$, $c(X)\gamma_L$, and
$\ii c(T)\gamma_L$.
\end{theorem}
\begin{proof}
Products, spatial derivatives, and commutators with algebra coefficients preserve the space of algebra-valued left Clifford matrices. Thus every numerical matrix factor in $E_\Psi$ and $Q$ belongs to that space. Lemma~\ref{lem:vanish} annihilates both terms in~\eqref{eq:super-general}.
\end{proof}
The grading in this theorem is exterior parity $\Gamma$. Replacing it by $\gamma_L$ or using a spinor supertrace defines a different functional, to which the theorem does not apply.

\subsection{The divergence coupling}
For a one-form $X=X_jdx^j$ with self-adjoint coefficients, write
\begin{equation}
 d_X:=\Div X=g^{ij}\partial_iX_j.
\end{equation}
This notation denotes the divergence of the metric-dual vector field, not the exterior derivative $dX$.

\begin{theorem}\label{thm:divergence}
For the self-adjoint odd perturbation $\Psi=c(T)+c(X)\Gamma$,
\begin{equation}\label{eq:superdiv}
 \frac{\SL(f)}{r\nu\rho}
 =3\tau(fNd_X)+\beta\tau(f[d_X,N]).
\end{equation}
In particular,
\begin{equation}\label{eq:superdiv1}
 \frac{\SL(1)}{r\nu\rho}
 =-3g^{ij}\tau((\partial_iN)X_j).
\end{equation}
\end{theorem}
\begin{proof}
Work in a numerical orthonormal frame and put $C=c(T)$ and $Y=c(X)$.
The square and the first-order coefficient are
\[
 \Psi^2=C^2-Y^2+[C,Y]\Gamma,\qquad
 b^a=\{c_a,C\}+[c_a,Y]\Gamma.
\]
A product of a cubic and a linear Clifford monomial has no scalar component. Its ordinary exterior trace therefore vanishes, independently of the order of its algebra coefficients. Moreover, $\{c_a,C\}$ is a linear combination of quadratic monomials whose supports exclude $a$, whereas $[c_a,Y]$ is a combination of quadratic monomials whose supports include $a$. These two families are trace-orthogonal. Together with Lemma~\ref{lem:vanish}, this proves
\[
 \strL(\Psi^2)=0,\qquad
 \sum_a\strL(b^ab^a)=0.
\]
The derivative term instead gives
\[
 \strL(c^j\partial_j\Psi)
 =\trL(c^jc^k)\partial_jX_k=-r d_X.
\]
Equation~\eqref{eq:derivative-survives} consequently yields
$\strL E_\Psi=-r d_X$.

We also have $\strL b^j=\strL u^j=0$. The same support orthogonality shows that the contracted $bu$ and $ub$ terms in~\eqref{eq:Q} have zero supertrace, even with the inserted algebra coefficients. The divergence of $u^j$ contributes zero as well. Thus only the commutator part of $w$ remains:
\[
 \strL Q=-[\strL V_0,N]=r[d_X,N].
\]
Substitution into~\eqref{eq:super-general} proves~\eqref{eq:superdiv}.
Taking $f=1$ eliminates the trace of the commutator; integration by parts proves~\eqref{eq:superdiv1}.
\end{proof}

\subsection{A coupling of two three-form perturbations}
Let $S=\sum_IS_Ie^I$ and $T=\sum_IT_Ie^I$ have self-adjoint coefficients. Define
\begin{equation}\label{eq:doubletorsion}
 \Psi_{S,T}=c(S)+\ii c(T)\Gamma,\qquad
 C_{S,T}=\sum_I[S_I,T_I].
\end{equation}
Then $C_{S,T}^*=-C_{S,T}$, and $\Psi_{S,T}$ is self-adjoint and odd.
The contraction defining $C_{S,T}$ is invariant under real orthonormal changes of coframe.

\begin{theorem}\label{thm:double}
The graded Hamiltonian residue of $\Psi_{S,T}$ is
\begin{equation}\label{eq:superdouble}
 \frac{\mathscr L_{\Gamma;S,T}(f)}{r\nu\rho}
 =-\ii\left(3\tau(fNC_{S,T})
              +\beta\tau(f[C_{S,T},N])\right).
\end{equation}
Each single perturbation $c(S)$ or $\ii c(T)\Gamma$ gives zero, but their sum can give a nonzero graded residue.
\end{theorem}
\begin{proof}
Set $C=c(S)$ and $Z=c(T)$. Since both anticommute with $\Gamma$,
\[
 \Psi_{S,T}^2=C^2+Z^2+\ii[C,Z]\Gamma.
\]
Lemma~\ref{lem:vanish} and the first identity in~\eqref{eq:clifftraces} give
\[
 \strL(\Psi_{S,T}^2)
 =\ii\trL[C,Z]
 =\ii r\sum_I[S_I,T_I].
\]
Here the final commutators are not removed: the partial trace is evaluated before the canonical trace and before multiplication by the weight or the lapse.

The derivative term has zero supertrace because the only potentially nonzero ordinary traces involve one linear and one cubic Clifford monomial. The coefficient $\{c_a,C\}$ is quadratic in Clifford matrices, while the Clifford part of $\ii[c_a,Z]\Gamma$ is quartic. Their mixed products have no scalar component. Hence their mixed supertraces vanish, including after insertion of arbitrary algebra coefficients. The unmixed terms vanish by Lemma~\ref{lem:vanish}. It follows that
\[
 \strL E_\Psi=\ii rC_{S,T},\qquad \strL b^a=0.
\]
Applying the same orthogonality to~\eqref{eq:u}--\eqref{eq:Q} eliminates the contracted $bu$ and $ub$ terms and the differentiated $u$ term. Therefore
\[
 \strL Q=-[\strL V_0,N]
 =-\ii r[C_{S,T},N].
\]
Theorem~\ref{thm:general} proves~\eqref{eq:superdouble}.
\end{proof}

\begin{remark}
The nonzero term in~\eqref{eq:superdouble} comes from the mixed part of $\Psi_{S,T}^2$. It is therefore absent from the sum of the two single-perturbation graded residues. If $[S_I,T_I]=0$ for every $I$, the functional vanishes. The converse need not hold, since the contraction and the total trace can cause cancellations.
\end{remark}

\begin{remark}[Comparison with a weighted commutator residue]
\label{rem:sitarz-comparison}
For a different four-dimensional Laplace-type family,
\cite[Proposition 4.1]{SitarzMinimal} contains the term
$\tau(h^2[T_a,\delta_a(h^2)])$. In that notation,
$h$ is a positive invertible conformal factor,
$\delta_a$ is a canonical derivation, and $T_a$ parametrizes a
first-order correction; it is not a coefficient of our three-form $T$.
Trace cyclicity gives
\begin{align*}
 \tau(h^2[T_a,\delta_a(h^2)])
 &=\tau([h^2,T_a]\delta_a(h^2)),\\
 \tau(N[S_I,T_I])&=\tau([N,S_I]T_I).
\end{align*}
The shared algebraic mechanism is a commutator paired with a
noncentral weight. In \eqref{eq:superdouble}, this pairing is produced
by the mixed Clifford term and the specified Hamiltonian ordering.
The conformal factor $h$ changes the principal symbol in the former
construction, whereas the lapse $N$ is inserted into the functional
without changing $q$. The two formulas are consequently not related
by substituting $h=N$.
\end{remark}

\begin{samepage}
\begin{corollary}[Detection by positive normalized lapses]\label{cor:detect}
At a fixed parameter value, let $K_{S,T}=\ii C_{S,T}$. The following conditions are equivalent:
\begin{enumerate}[label=\textup{(\roman*)}]
 \item $\mathscr L_{\Gamma;S,T}(1)=0$ for every strictly positive smooth lapse $N$ satisfying $\tau(N)=1$;
 \item $K_{S,T}=0$.
\end{enumerate}
If $K_{S,T}\ne0$, the graded residue assumes both signs on this class of lapses.
\end{corollary}
\end{samepage}
\begin{proof}
We have $K_{S,T}=K_{S,T}^*$ and $\tau(K_{S,T})=0$. The unweighted formula in Theorem~\ref{thm:double} reads
\[
 \frac{\mathscr L_{\Gamma;S,T}(1)}{r\nu\rho}
 =-3\tau(NK_{S,T}).
\]
Thus \textup{(ii)} implies \textup{(i)}. If $K_{S,T}\ne0$, choose
$0<\varepsilon<\|K_{S,T}\|^{-1}$ and set
$N_\pm=1\pm\varepsilon K_{S,T}$. These are strictly positive smooth lapses with $\tau(N_\pm)=1$, and
\[
 \frac{\mathscr L_{\Gamma;S,T}^{\,N_\pm}(1)}{r\nu\rho}
 =\mp3\varepsilon\,\tau(K_{S,T}^2).
\]
The superscript records the lapse used in the functional. Faithfulness of $\tau$ makes the right-hand sides nonzero and of opposite signs. This proves the converse and the final assertion.
\end{proof}
The detection statement concerns the contracted commutator
$\sum_I[S_I,T_I]$; it does not assert that each individual commutator is detected separately.

\begin{corollary}\label{cor:constant-super}
For any self-adjoint odd perturbation and any spatially constant lapse
$N=N(t)1$, one has $\SL(1)=0$.
\end{corollary}
\begin{proof}
In this case $Q=0$. Put $\Tt_\Gamma=\tau\circ\strL$ and work in a numerical orthonormal frame. Graded cyclicity gives
$\Tt_\Gamma(\Psi^2)=0$. Expanding
$(c_a\Psi+\Psi c_a)^2$, its first and last terms cancel under $\Tt_\Gamma$ by graded cyclicity, and its middle terms cancel using $c_a^2=-\id$. Thus
$\Tt_\Gamma(\{c_a,\Psi\}^2)=0$. Finally,
$\Tt_\Gamma([c^j,\partial_j\Psi])=0$ follows from
$\tau\circ\partial_j=0$. Hence $\Tt_\Gamma(E_\Psi)=0$, and
\eqref{eq:super-general} proves the assertion.
\end{proof}

\section{Exact Fourier examples}\label{sec:examples}
\subsection{An ordinary residue detecting the deformation}
Let $g=I_n$ be independent of the parameter, and choose $U=U_1$ and $V=U_2$ with
\begin{equation}
 UV=e^{\ii\alpha}VU,\qquad \alpha=2\pi\Theta_{12}.
\end{equation}
For real parameters $\kappa,\epsilon,\ell$ with $\kappa>|\epsilon|$, set
\begin{equation}\label{eq:Fourierdata}
 N=\kappa+\frac\epsilon2(U+U^*),\qquad
 T_{123}=a=\ell(V+V^*),\qquad T_I=0\quad(I\ne123),
\end{equation}
and take $\lambda=1$. The lapse is strictly positive and has a smooth inverse.
Writing $s=\sqrt{\kappa^2-\epsilon^2}$, we obtain
\begin{align}
 \tau(Na^2)&=2\kappa\ell^2,\qquad
 \Eg(N)=\kappa-s,\\
 \Cg(a)&=2\ell^2\left[
 (1-\cos\alpha)^2\left(\frac{\kappa^2}{s}-\kappa\right)
 +\sin^2\alpha\,(\kappa-s)\right].
 \label{eq:FourierC}
\end{align}
Theorem~\ref{thm:torsion} therefore gives
\begin{equation}\label{eq:Fourierordinary}
 \frac{\LL_T(1)}{2^n\nu_{n-1}}
 =12\kappa\ell^2-\frac{n-2}{4}(\kappa-s)
 -\frac{3(n-2)}4\Cg(a).
\end{equation}

Here is a direct verification of the energy formulas. In the commutative subalgebra generated by $U$, let $h(x)=\kappa+\epsilon\cos x$, and let
$\langle\cdot\rangle$ denote normalized integration over a period of length $2\pi$. Elementary integration gives
\[
 \langle h^{-1}\rangle=s^{-1},\qquad
 \epsilon^2\langle\sin^2x/h\rangle=\kappa-s,\qquad
 \epsilon^2\langle\cos^2x/h\rangle=\kappa^2/s-\kappa.
\]
The relation $Vh(U)=h(e^{-\ii\alpha}U)V$ and Fourier orthogonality imply
\[
 \Cg(a)=\ell^2\left\langle
 \frac{(h(x-\alpha)-h(x))^2+(h(x+\alpha)-h(x))^2}{h(x)}
 \right\rangle.
\]
Expanding the numerator gives~\eqref{eq:FourierC}. Substituting these
integrals into Theorem~\ref{thm:torsion} yields
\eqref{eq:Fourierordinary}.

If $\epsilon\ell\ne0$ and $\alpha\notin2\pi\Z$, then $\Cg(a)>0$. In dimension four the common residue factor is
$2^4\nu_3=32\pi^2$.

\subsection{A nonzero divergence coupling}
Keep $g=I_n$ and the lapse in~\eqref{eq:Fourierdata}, but take
$X_j=\partial_jN$ and $\Psi=c(X)\Gamma$. Theorem~\ref{thm:divergence} gives
\begin{equation}\label{eq:superexample1}
 \SL(1)=-3r\nu\sum_j\tau((\partial_jN)^2)
       =-\frac32r\nu\epsilon^2.
\end{equation}
This value can remain nonzero in the commutative limit. It records the coupling of the graded perturbation to a nonconstant lapse, rather than noncommutativity alone.

\subsection{A graded three-form coupling detecting the deformation}
With the same pair of generators, define
\begin{equation}\label{eq:double-example}
 a=U+U^*,\qquad b=V+V^*,\qquad
 K=\ii[a,b],\qquad N=\kappa+\eta K,
 \qquad \kappa,\eta\in\R,\quad\kappa>8|\eta|.
\end{equation}
Then $K=K^*$ and $\|K\|\le2\|a\|\|b\|\le8$, so $N$ is strictly positive and its inverse is smooth. Set
\[
 S=a\,e^1\wedge e^2\wedge e^3,\qquad
 T=b\,e^1\wedge e^2\wedge e^3,\qquad
 \Psi=c(S)+\ii c(T)\Gamma.
\]

\begin{proposition}\label{prop:double-example}
For this model,
\begin{equation}\label{eq:super-Fourier}
 \mathscr L_{\Gamma;S,T}(1)
 =-48\eta\,2^n\nu_{n-1}\sin^2(\pi\Theta_{12}).
\end{equation}
In particular, the graded residue is nonzero if $\eta\ne0$ and
$\Theta_{12}\notin\Z$.
\end{proposition}
\begin{proof}
Here $C_{S,T}=[a,b]=-\ii K$ and $\tau(K)=0$. Theorem~\ref{thm:double} yields
\[
 \frac{\mathscr L_{\Gamma;S,T}(1)}{r\nu}
 =-3\tau(NK)=-3\eta\tau(K^2).
\]
The commutator $[a,b]$ is a sum of four monomials with distinct Fourier degrees $(\pm1,\pm1)$. They are orthogonal for the canonical trace, and each coefficient has squared modulus
$|1-e^{\ii\alpha}|^2=4\sin^2(\alpha/2)$. Consequently,
\[
 \tau(K^2)=\tau([a,b]^*[a,b])
          =16\sin^2(\alpha/2).
\]
Substituting $\alpha=2\pi\Theta_{12}$ proves~\eqref{eq:super-Fourier}.
The calculation uses the canonical Fourier trace and is valid for rational as well as irrational deformation parameters.
\end{proof}

\section{Discussion}\label{sec:discussion}
The calculations distinguish three choices in an ordered Hamiltonian-type
residue: the temporal identification of the exterior module, the order of
the noncentral lapse factors, and the grading inserted into the trace.
The first fixes the velocity symbol, the second fixes the local correction
$Q$, and the third determines which Clifford components survive.
Proposition~\ref{prop:volume} provides a reference point: the leading
ordinary residue is insensitive to $\Psi$, and its exterior-graded
counterpart vanishes. The perturbation data appear at lower symbol orders.

For ordinary traces, the trace-free condition on $b^j$ converts the
noncentral correction into a sum of nonnegative quadratic forms with
negative coefficients. Three-form and exterior-graded perturbations give
different numerical multiplicities.

For the exterior supertrace, the main information lies in the untraced
potential. Its derivative part yields the one-form divergence pairing.
For the two three-form perturbations, the surviving cross term is the
contracted coefficient commutator. Positive normalized lapses separate
this density, but the functional neither separates all its summands nor
recovers an arbitrary torsion tensor. The Fourier example detects the
selected deformation parameter under the prescribed generator
identification; it does not classify noncommutative tori or reconstruct
the full matrix $\Theta$.

The fixed-principal-symbol viewpoint also suggests a variational
question, motivated by \cite{SitarzMinimal}. One may fix $g$ and $N$,
specify a class of admissible self-adjoint perturbations, and study
stationarity of the ordinary functional with respect to their
coefficients. The potential and commutator terms in
\eqref{eq:energygeneral} need not have a common sign, so existence or
uniqueness of a minimizer requires a separate argument.
For the graded functional, Corollary~\ref{cor:detect} already gives
both signs when the lapse varies; positivity cannot be inferred from
its residue definition.

The assumptions on the principal symbol are also essential. When the
metric coefficients become noncentral, $q(\xi)$ is algebra-valued and
the inverse-power recursion used here must be replaced by a genuinely
noncommutative principal-symbol calculation. The asymmetric
noncommutative torus of D\k{a}browski and Sitarz
\cite{DSAsymmetric} illustrates this distinction: a positive coefficient
in the commutant rescales one component of the Dirac operator, and
the curvature calculation uses a rearrangement lemma. Such
coefficients change the metric part of the operator and cannot be
treated as the zero-order perturbation $\Psi$ in the present formulas.
A different temporal
identification changes the velocity computation. Finally, replacing
exterior parity by spinor chirality leads to a different graded residue.
These extensions require additional arguments beyond the formulas proved
here.

\appendix
\section{Clifford multiplicities for the ordinary functional}
The ordinary formulas admit a common algebraic form. Suppose numerical
self-adjoint matrices $F_A$ satisfy
\begin{align*}
 \trL(F_AF_B)&=r\delta_{AB},\\
 \trL\{c_j,F_A\}&=0,\\
 \sum_j\trL\bigl(\{c_j,F_A\}\{c_j,F_B\}\bigr)
 &=-4\chi r\delta_{AB}.
\end{align*}
For self-adjoint coefficients $\phi_A\in\A$ and
$\Psi=\sum_A\phi_AF_A$, Lemma~\ref{lem:energy} yields
\begin{align}
 \frac{\LL(1)}{r\nu\rho}
 ={}&K_g\tau(N^{-1})
 +3(\chi-1)\sum_A\tau(N\phi_A^2)\notag\\
 &-\frac{n-2}{4}\Eg(N)
 -\frac{\chi(n-2)}4\sum_A\Cg(\phi_A).
\end{align}
The relevant multiplicities are
\begin{center}
\begin{tabular}{@{}cccc@{}}
\toprule
Perturbation & Numerical basis & $\chi$ & $v_\Psi$\\
\midrule
$c(T)$ & $c_I$, $|I|=3$ & $3$ & $-2\sum_I T_I^2$\\
$c(X)\Gamma$ & $c_a\Gamma$ & $n-1$ & $-(n-2)\sum_aX_a^2$\\
$\ii c(T)\Gamma$ & $\ii c_I\Gamma$, $|I|=3$ & $n-3$
 & $-(n-4)\sum_I T_I^2$\\
\bottomrule
\end{tabular}
\end{center}
All entries use the full exterior representation and its unnormalized
matrix trace. In particular, the common residue factor in dimension
four is $r\nu_3=32\pi^2$.

\section*{Statements and declarations}

\paragraph{Funding.}
This work was supported by the Natural Science Foundation of Xinjiang
Uygur Autonomous Region (No.~2024D01C341), the Common Scientific Research
Project of Yili Normal University (No.~2025PTYB005), and the National
Natural Science Foundation of China (No.~11771070).

\paragraph{Data availability.}
All mathematical results supporting this study are presented in the article.

\paragraph{Conflict of interest.}
The authors declare that they have no conflicts of interest.

\paragraph{Ethics approval and consent to participate.}
Not applicable.

\paragraph{Consent for publication.}
All authors have approved the manuscript for publication.

\paragraph{Author contributions.}
J.H. and Y.W. contributed to the conception and design of the study.
J.H. wrote the first draft. J.H. and Y.W. revised the manuscript and
approved the final version.

\end{document}